\documentclass[12pt,twoside,leqno,a4paper]{article}

\usepackage{amsmath,amsthm}
\usepackage{amssymb}
\usepackage{enumitem}
\usepackage[T1]{fontenc}
\usepackage{lmodern,mathrsfs}
\usepackage{needspace}
\usepackage[expansion=false]{microtype}
\usepackage[hidelinks,bookmarksnumbered=true,hyperfootnotes=false,colorlinks=true,linkcolor=blue,citecolor=blue,urlcolor=blue,
  pdfauthor={Junyun Chen},
  pdftitle={An explicit open image theorem for products of abelian varieties of GL2-type}]{hyperref}
\newtheorem{theorem}{Theorem}[section]
\newtheorem{corollary}[theorem]{Corollary}
\newtheorem{lemma}[theorem]{Lemma}
\newtheorem{proposition}[theorem]{Proposition}

\numberwithin{equation}{section}

\allowdisplaybreaks[2]
\newcommand{\Z}{\mathbb Z}
\newcommand{\Q}{\mathbb Q}
\newcommand{\F}{\mathbb F}
\newcommand{\ZZ}{\widehat{\mathbb Z}}
\newcommand{\OO}{\mathcal O}
\newcommand{\BB}{\mathscr B}
\newcommand{\sli}{\mathfrak{sl}_2}
\newcommand{\id}{I_2}
\newcommand{\cyc}{\mathrm{cyc}}
\newcommand{\tors}{\mathrm{tors}}
\DeclareMathOperator{\Gal}{Gal}
\DeclareMathOperator{\End}{End}
\DeclareMathOperator{\Hom}{Hom}
\DeclareMathOperator{\GL}{GL}
\DeclareMathOperator{\SL}{SL}
\DeclareMathOperator{\PSL}{PSL}
\DeclareMathOperator{\PGL}{PGL}
\DeclareMathOperator{\tr}{tr}
\DeclareMathOperator{\diag}{diag}
\DeclareMathOperator{\pr}{pr}
\DeclareMathOperator{\Span}{Span}
\DeclareMathOperator{\Aut}{Aut}

\newcommand{\bibdoi}[1]{\par\nopagebreak\noindent
  DOI: \href{https://doi.org/#1}{\nolinkurl{#1}}}

\begin{document}

\title{An explicit open image theorem for products of abelian varieties of $\mathrm{GL}_2$-type}

\author{Junyun Chen\\
School of Mathematics and Statistics\\
Hainan University\\
Haikou 570228, China\\
E-mail: jychen@hainanu.edu.cn}
\date{}
\maketitle

\renewcommand{\thefootnote}{}
\footnotetext{\normalsize 2020 \emph{Mathematics Subject Classification}: Primary 11G10; Secondary 11F80, 20E18, 20G25.\par}
\footnotetext{\normalsize\emph{Key words and phrases}: Adelic Galois representations, real multiplication, open image theorem, isogenies.\par}
\renewcommand{\thefootnote}{\arabic{footnote}}
\setcounter{footnote}{0}

\begin{abstract}
\normalsize
Let $A_1,\ldots,A_n$ ($n\ge2$) be abelian varieties of
$\mathrm{GL}_2$-type over a number field $K$ of degree $d$,
pairwise nonisogenous over $\overline K$. Suppose that all
geometric endomorphisms of each $A_i$ are defined over $K$ and
that its endomorphism algebra is a totally real field of degree
$\dim A_i$. Put $r=\max_i\dim A_i$ and
$H=\max\{1,\log d,\max_i h_F(A_i)\}$, where $h_F$ denotes the
stable Faltings height. We prove that the index of the adelic
Galois image of $A_1\times\cdots\times A_n$ in the group of
tuples with common determinant is at most
$\bigl(C_r(dH^2)^{\gamma_r}\bigr)^{n(n-1)}$, with explicit
constants $C_r$ and $\gamma_r$ depending only on $r$. By treating
pairs of factors, we apply the isogeny theorem only in dimensions
at most $4r$. We also bound the degree over $K(\mu_\infty)$ of
the intersection of the full torsion fields of any two disjoint
subproducts.
\end{abstract}

\section{Introduction}\label{intro}

Let $K$ be a number field and $\overline K$ an algebraic closure.
The Weil pairing identifies the determinant of the Galois
representation of an elliptic curve over $K$ with the cyclotomic
character. On a product of elliptic curves the determinants of the
individual representations therefore coincide.

Lombardo \cite{Lombardo} obtained an explicit form of Serre's open
image theorem \cite{Serre} for elliptic curves without complex
multiplication. For a product of such curves, pairwise nonisogenous
over $\overline K$, he bounded the index of the adelic image in the group
of tuples with equal determinant \cite{LombardoProducts}. We consider
the corresponding problem for abelian varieties of $\GL_2$-type
with real multiplication.

Let $A_1,\ldots,A_n$ be abelian varieties over $K$, with $n\ge2$,
pairwise nonisogenous over $\overline K$. For each $i$ let
$g_i=\dim A_i$. We assume that
\[
 \begin{gathered}
  \End_K(A_i)=\End_{\overline K}(A_i),\\
  E_i=\End_K(A_i)\otimes_\Z\Q
      \quad\text{is a totally real field of degree }g_i.
 \end{gathered}
\]
The fields $E_i$ may coincide. Each $A_i$ is absolutely simple,
since its geometric endomorphism algebra has no nontrivial idempotent.
Thus $\Hom_{\overline K}(A_i,A_j)=0$ for $i\ne j$.

Ribet \cite{Ribet} studied the representations attached to a
single factor. For such varieties Lombardo \cite{LombardoRM}
obtained an explicit surjectivity criterion at unramified primes.

Chen, Cheng and Cui \cite[\S2]{CCC} proved openness for the
product. To bound the index, one must also control relations
between distinct factors. For instance, two residual representations
with large images may become isomorphic over a quadratic extension.
The individual index bounds of \cite{Single} alone do not
control the primes at which this occurs.

\Needspace{6\baselineskip}
\subsection{The common determinant}

Denote by $G_K=\Gal(\overline K/K)$ the absolute Galois group of $K$.
For a prime $\ell$, let $T_\ell(A_i)$ be the Tate module and let
$V_\ell(A_i)=T_\ell(A_i)\otimes_{\Z_\ell}\Q_\ell$. By
\cite[Parts I and IV]{Ribet}, $V_\ell(A_i)$ has rank two over
$E_i\otimes\Q_\ell$. Its determinant is the $\ell$-adic cyclotomic
character $\chi_\ell$ for every $i$.

To measure the index integrally we choose a lattice in each
$V_\ell(A_i)$. Let $\OO_i$ denote the ring of integers of $E_i$ and let
\[
 R_{i,\ell}=\OO_i\otimes_\Z\Z_\ell
      =\prod_{\lambda\mid\ell}\OO_{E_{i,\lambda}},\qquad
 T_{i,\ell}^*=R_{i,\ell}T_\ell(A_i)\subset V_\ell(A_i).
\]
If $\End_K(A_i)=\OO_i$, this is the original Tate module.
In general it is the smallest $R_{i,\ell}$-lattice containing it.
Each local component is torsion-free over a discrete valuation ring,
hence free of rank two.

In bases of these lattices the joint representation
$\rho_\ell=(\rho_{1,\ell},\ldots,\rho_{n,\ell})$ takes values in
\[
 \Delta_\ell=\left\{(x_i)\in\prod_{i=1}^n\GL_2(R_{i,\ell}):
    \det x_1=\cdots=\det x_n\in\Z_\ell^\times\right\}.
\]
We compare the determinants via the scalar inclusions
$\Z_\ell^\times\hookrightarrow R_{i,\ell}^\times$.
Let $\Gamma_\ell=\rho_\ell(G_K)$. We seek to bound
\[
 [\Delta:\Gamma],\qquad
 \Delta=\prod_\ell\Delta_\ell,\qquad
 \Gamma=\left(\prod_\ell\rho_\ell\right)(G_K).
\]
The same upper bound applies if we restrict $\Delta$ to the
stabilizer of the original Tate modules.

\Needspace{6\baselineskip}
\subsection{The index bound}

Let $r=\max_i g_i$, $d=[K:\Q]$ and
\[
 H=\max\{1,\log d,h_F(A_1),\ldots,h_F(A_n)\}.
\]
Here $h_F$ is the stable Faltings height in the normalization of
\cite[\S2]{Lombardo}.

\Needspace{8\baselineskip}
\begin{theorem}\label{main}
Under the above assumptions,
\[
 [\Delta:\Gamma]\le
 \left(C_r(dH^2)^{\gamma_r}\right)^{n(n-1)}.
\]
Here $C_r$ and $\gamma_r$ depend only on $r$. Explicit expressions
for both are obtained in \S\ref{end}.
\end{theorem}

The isogeny theorem will be applied only to varieties of dimension
at most $4r$. The factor $n(n-1)$ arises when we sum the contributions
of the pairs $A_i,A_j$.

\Needspace{8\baselineskip}
\subsection{Primes and torsion fields}\label{precise}

The next theorem separates the contribution of the cyclotomic
character. For each pair, $P(x)$ bounds the product of the exceptional
primes. If each prime is raised to the congruence level of
Corollary~\ref{pair}, the product is at most $W(x)$.
Both functions are defined in \eqref{constants}.
The factor $\kappa_r$ of \S\ref{isogenies} accounts for the change
of height on passing to maximal orders. If all the endomorphism
rings are maximal, one may take $\kappa_r=1$.

For a set $S$ of primes denote the corresponding projection by
$\pr_S$. Let $K^\cyc=K(\mu_\infty)$. For a set $I$ of indices
denote by $F_I$ the compositum over $K^\cyc$ of the fields
$K(A_i[\tors])$ with $i\in I$.

\Needspace{8\baselineskip}
\begin{theorem}\label{refined}
Let $x=\kappa_r^2dH^2$, $g=\sum_i g_i$ and let $D_K$ be the absolute
value of the discriminant of $K$. Then
\[
 [\Delta:\Gamma]\le
 [K\cap\Q(\mu_\infty):\Q]\,2^{3g(n-2)}W(x)^{3g(n-1)} .
\]
For $S=\{\ell:\ell>P(x),\ \ell\nmid D_K\}$ we have
\[
 \pr_S\Gamma=\prod_{\ell\in S}\Delta_\ell .
\]
Moreover, for disjoint nonempty sets $I,J\subseteq\{1,\ldots,n\}$,
\[
 [F_I\cap F_J:K^\cyc]\le 2^{3g(n-2)}W(x)^{3g(n-1)}.
\]
For the last assertion the constants may be computed using just the
factors indexed by $I\cup J$.
\end{theorem}

In particular, for the intersection of the torsion fields of $A_1$
and $A_2$ over $K^\cyc$ we may take $n=2$ and $g=g_1+g_2$,
irrespective of the other factors.

\Needspace{6\baselineskip}
\subsection{Outline of the proof}

Let $B=A_i\times A_j$. The two applications of the isogeny theorem
in \S\ref{isogenies} concern $B$ and $B^2$. On $B$,
an isomorphism of residual representations defines a graph in
$B[\ell]$. By taking the sum of the graphs for several primes we
bound their product with a single isogeny.

On $B^2$, an ordered basis of $B[\ell^k]$ is a single torsion point.
Its Galois orbit determines the reduction modulo $\ell^k$ of the
algebra spanned by the image. At a ramified place the reduction modulo the
square of the maximal ideal detects an obstruction to lifting
(\S\ref{lifting}). In \S\ref{exceptions} we bound the additive
indices for a pair over a single extension of $K$. The local results
of \cite{Single} then translate these bounds into congruence levels
for the derived image of the pair (\S\ref{local}).

The passage from pairs to the full product uses successive
commutators as in \cite[\S3]{LombardoProducts}. We treat the
relations between distinct rational primes in \S\ref{combine}.

\Needspace{8\baselineskip}
\section{Isogeny estimates}\label{isogenies}

For a finite extension $L/K$ in $\overline K$ let
$G_L=\Gal(\overline K/L)$. We use the explicit isogeny theorem of
Gaudron and R\'emond \cite[Th\'eor\`eme~1.4]{GR}, in the form
of \cite[Theorem~2.1]{Lombardo}. For each positive integer $s$, let
\[
 c_s=(14s)^{64s^2},\qquad \tau_s=2^{10}s^3.
\]
If $B/L$ has dimension $s$ and
$B^*/L$ is $L$-isogenous to $B$, there is an $L$-isogeny
$B^*\longrightarrow B$ of degree at most
\begin{equation}\label{b}
 b([L:\Q],s,h_F(B)),\qquad
 b(D,s,h)=\left(c_sD\max\{1,h,\log D\}^2\right)^{\tau_s}.
\end{equation}
We use the additivity of the stable height under products and its
invariance under finite extensions of the ground field.

\Needspace{6\baselineskip}
\subsection{Maximal orders}

For fixed $i$ the lattices $T_{i,\ell}^*$ are the Tate modules
of a single quotient of $A_i$. To bound its height, let
\[
 \kappa_r=1+\tfrac12\tau_r(\log c_r+3).
\]
If all the endomorphism rings are maximal we take $\kappa_r=1$.

\Needspace{5\baselineskip}
\begin{lemma}\label{orders}
For the proof of Theorem~\ref{refined} we may assume
$\End_K(A_i)=\OO_i$ for all $i$, provided we use $H_0=\kappa_r H$
as an upper bound for the heights. If all the orders are already
maximal, we take $H_0=H$.
\end{lemma}
\begin{proof}
Fix $i$. The Galois-stable subgroups
\[
 C_\ell=T_{i,\ell}^*/T_\ell(A_i)
       \ \subseteq\ V_\ell(A_i)/T_\ell(A_i)=A_i[\ell^\infty]
\]
vanish unless $\ell$ divides $[\OO_i:\End_K(A_i)]$. For the
quotient map $\pi:A_i\to A_i^*=A_i/\bigoplus_\ell C_\ell$ we have
\[
 (V_\ell\pi)^{-1}\bigl(T_\ell(A_i^*)\bigr)=T_{i,\ell}^*
 \qquad\text{for every }\ell.
\]

Every element of $\OO_i$ therefore acts integrally on all Tate
modules of $A_i^*$. To see that it is an endomorphism over $K$,
choose an integer $m>0$ clearing its denominator. The resulting
endomorphism kills $A_i^*[m]$ and
hence factors through multiplication by $m$. The reverse inclusion
follows from integrality of endomorphisms.

These isogenies preserve the representations on the indicated
lattices and the kernels of the rational representations. In
particular the full torsion fields are unchanged. By \eqref{b}
there is a $K$-isogeny $A_i^*\to A_i$ of degree at most $b(d,r,H)$.
The isogeny inequality for the stable Faltings height
\cite[Lemma~5]{Faltings} implies
\[
 h_F(A_i^*)\le H+\tfrac12\log b(d,r,H)
     \le H+\tfrac12\tau_r(\log c_r+3)H .
\]
Here $\log d\le H$ and $\log H\le H$. This proves the lemma.
\end{proof}

Henceforth we make this replacement and retain the notation $A_i$.
Thus $x=dH_0^2$.

\Needspace{6\baselineskip}
\subsection{The orbit of a basis}

Let $B$ be one of the $A_i$ or a product
$A_i\times A_j$ with $i\ne j$, and let $m=\dim B$. Then
$R_\ell=\End_K(B)\otimes\Z_\ell$ is a product of rings of integers
of local fields, of total rank $m$ over $\Z_\ell$. Denote by
$\rho_{B,\ell}$ the action on $T_\ell(B)$ in an $R_\ell$-basis, and let
\[
 \BB_\ell(B,L)=\Span_{\Z_\ell}\rho_{B,\ell}(G_L),\qquad
 i_\ell(B,L)=[M_2(R_\ell):\BB_\ell(B,L)].
\]
Since the image is a group, its span is an algebra. The argument
of \cite[\S2]{Single} applies to any finite set of primes at once.

\Needspace{5\baselineskip}
\begin{proposition}\label{span}
For every finite set $J$ of rational primes,
\[
             \prod_{\ell\in J}i_\ell(B,L)\le b([L:\Q],2m,2h_F(B)).
\]
Each index is a power of $\ell$, and
$i_\ell(B,L)\mid i_\ell(B,L')$ if $L\subseteq L'$.
\end{proposition}
\begin{proof}
Fix $k\ge1$. For $\ell\in J$ let $e_1,e_2$ be the induced basis of
$B[\ell^k]$ over $R_\ell/\ell^kR_\ell$. The additive isomorphism
\[
 M_2(R_\ell/\ell^kR_\ell)\longrightarrow B^2[\ell^k],
 \qquad X\longmapsto(Xe_1,Xe_2)
\]
identifies the reduction of $\BB_\ell(B,L)$ with the subgroup
$C_\ell$ generated by the $G_L$-orbit of $(e_1,e_2)$.

Let $C=\bigoplus_{\ell\in J}C_\ell$ and let $\pi:B^2\to B^2/C$ be
the quotient map. Choose an $L$-isogeny $\psi:B^2/C\to B^2$ as
in \eqref{b}.

The use of both basis vectors forces $\psi\pi$ to kill all of
$B^2[\ell^k]$ for every $\ell\in J$. Indeed, each row $(a,b)$ of $\psi\pi\in M_2(\End_L B)$
satisfies $ae_1+be_2=0$. Both entries vanish in
$R_\ell/\ell^kR_\ell$ by the choice of the basis. Hence
\[
 \prod_{\ell\in J}\ell^{4mk}\ \bigm|\ \deg(\psi\pi)
             =\deg\psi\prod_{\ell\in J}|C_\ell|.
\]
Dividing by the order of $C$, we obtain
\[
 \prod_{\ell\in J}
 \bigl[M_2(R_\ell):\BB_\ell(B,L)+\ell^k M_2(R_\ell)\bigr]
 =\prod_{\ell\in J}\frac{\ell^{4mk}}{|C_\ell|}
 \ \bigm|\ \deg\psi .
\]
Each index is nondecreasing in $k$, and the bound for $\deg\psi$
is independent of $k$. Hence the indices stabilize.

Since each $\BB_\ell(B,L)$ is closed, the limiting index is
$i_\ell(B,L)$.
The divisibility for $L\subseteq L'$ follows from inclusion of the
corresponding algebras.
\end{proof}

\Needspace{6\baselineskip}
\subsection{Graphs of isomorphisms}

We apply the graph construction of \cite[\S2]{CCC} to several
primes at once, this time on $A_i\times A_j$.

For a prime $\lambda$ of $E_i$ above $\ell$,
denote its residue field by $k_\lambda$. The group $A_i[\lambda]$
is a two-dimensional $k_\lambda$-vector space with the residual
action at $\lambda$. Indeed, in the $\lambda$-component of
$V_\ell(A_i)/T_\ell(A_i)$ it is $\lambda^{-1}T_\lambda/T_\lambda$,
where $T_\lambda$ is the local Tate lattice. This description also
applies when $\ell$ ramifies.

\Needspace{5\baselineskip}
\begin{lemma}\label{graph}
Fix $i\ne j$. For each $\ell$ in a finite set $J$, suppose there
exist primes $\lambda\mid\ell$ of $E_i$ and $\mu\mid\ell$ of $E_j$,
of the same residue degree $f_\ell$, and a $G_L$-equivariant
isomorphism of additive groups $A_i[\lambda]\to A_j[\mu]$. Then
\[
 \prod_{\ell\in J}\ell^{2f_\ell}
      \le b([L:\Q],g_i+g_j,h_F(A_i)+h_F(A_j)).
\]
\end{lemma}
\begin{proof}
Let $\varphi_\ell$ be one of the isomorphisms in the statement.
For $B=A_i\times A_j$ consider the quotient
\[
 \pi:B\longrightarrow B\Big/\bigoplus_{\ell\in J}
                 \operatorname{Graph}(\varphi_\ell),
 \qquad \deg\pi=\prod_{\ell\in J}\ell^{2f_\ell}.
\]
Choose an isogeny $\psi$ back to $B$ by \eqref{b}. Since
$\End_L(B)=\OO_i\times\OO_j$, we have $\psi\pi=(a,b)$ with
\[
 (aP,b\varphi_\ell(P))=(0,0)
 \qquad\text{for all }P\in A_i[\lambda].
\]
As $\varphi_\ell$ is onto, the kernel contains
$A_i[\lambda]\times A_j[\mu]$ for each $\ell\in J$. These
subgroups have pairwise coprime orders. Hence
\[
 (\deg\pi)^2=\prod_{\ell\in J}\ell^{4f_\ell}
       \ \bigm|\ \deg(\psi\pi)=\deg\psi\deg\pi,
\]
so $\deg\pi\le\deg\psi$.
\end{proof}

\Needspace{8\baselineskip}
\section{Lifting the residual image}\label{lifting}

At an unramified place, the $\ell$-th power of a lift of a
nontrivial unipotent detects the first congruence quotient. At a
ramified place $\ell$ already belongs to the square of the maximal
ideal. In this case we use the span of the image modulo that square.

Fix a prime $\ell\ge7$. Let $R=\prod_v O_v$, where the
$O_v$ are the rings of integers of finitely many finite extensions
of $\Q_\ell$. Denote the maximal ideals by $\mathfrak m_v$, the
residue fields by $k_v$, and the product of the ideals by $\mathfrak m$.
If $D$ is a profinite group let $D'$ denote its closed derived group.

\Needspace{6\baselineskip}
\subsection{The first congruence quotient}

For $v$ ramified, $O_v/\mathfrak m_v^2$ is isomorphic to the ring
of dual numbers over $k_v$. We shall need the following description
of the sections of reduction.

\Needspace{5\baselineskip}
\begin{lemma}\label{sections}
Let $k$ be a finite field of characteristic $\ell\ge7$ and
$A=k[\epsilon]/(\epsilon^2)$. Every section of
$\SL_2(A)\to\SL_2(k)$ is conjugate to the constant section by an
element of $1+\epsilon M_2(k)$.
\end{lemma}
\begin{proof}
Denote the section by $s$. We may suppose that $s$ fixes the
diagonal torus $D$ pointwise. Indeed
$|D|^{-1}\sum_{d\in D}s(d)d^{-1}$ reduces to $\id$ and intertwines
the two actions of $D$.

Let $u(t)=\id+tE_{12}$ and denote the lower left entry of $s(u(t))$
by $\epsilon h(t)$. Multiplication shows that $h$ is additive.
Conjugating by $\diag(a,a^{-1})$, we find
\[
                       h(a^2t)=a^{-2}h(t).
\]
Taking $a\in\F_\ell^\times$ with $a^4\ne1$, we obtain $h=0$.
The upper left entry now has the form $1+\epsilon b(t)$ with
$b$ additive and $b(a^2t)=b(t)$, so $b=0$ as well.
Thus $s(u(t))=u(t+\epsilon f(t))$ with $f$ additive and
$f(a^2t)=a^2 f(t)$. Every element of $k$ is a difference of two
squares. Hence $f(t)=ct$ for a constant $c\in k$.

The same calculation with $v(t)=\id+tE_{21}$ yields
$s(v(t))=v((1+\epsilon c')t)$. The element $u(1)v(-1)u(1)$
has square $-\id$, which the section fixes. Its lift has trace zero
by Cayley--Hamilton. On multiplying the three lifts we find that
this trace is $2-2(1+\epsilon c)(1+\epsilon c')$. Thus $c'=-c$.
Conjugation by $\diag(1+\epsilon c,1)$ now agrees with $s$ on both
root groups, which generate $\SL_2(k)$.
\end{proof}

The constant matrices span only $M_2(k)$ over $\F_\ell$. In the
next lemma the determinant condition allows us to use this
observation for the whole group once we know it for its derived
group.

\Needspace{5\baselineskip}
\begin{lemma}\label{lift}
Let $D\subseteq\GL_2(R)$ be closed with determinants in the diagonal
copy of $\Z_\ell^\times$. Suppose that the reduction of $D'$ is
$\prod_v\SL_2(k_v)$ and that for every ramified $v$ the image of $D$
spans $M_2(O_v/\mathfrak m_v^2)$ over $\F_\ell$. Then
$D'=\SL_2(R)$.
\end{lemma}
\begin{proof}
Let $N_j$ be the kernel of reduction modulo $\mathfrak m^j$ in
$\SL_2(R)$. Choose uniformizers $\pi_v$ of $O_v$. For $j\ge1$ the
first term of a matrix in $N_j$ induces an isomorphism
\[
 N_j/N_{j+1}\ \xrightarrow{\ \sim\ }\ \bigoplus_v\sli(k_v),
 \qquad (\id+\pi_v^j X_v)_v\longmapsto(\overline X_v)_v.
\]
The determinant condition forces each $\overline X_v$ to have
trace zero. Elementary matrices lift the two off-diagonal directions
and $\diag(a,a^{-1})$ lifts the diagonal one.

Let $M$ be the image of $D'\cap N_1$ in this direct sum for $j=1$.
Each summand is irreducible over $\F_\ell$ under conjugation.
For $X\in\sli(k_v)$, $t\in k_v$ and $E=E_{12}$ or $E_{21}$,
\[
 (\id+tE)X(\id-tE)-(\id-tE)X(\id+tE)=2t[E,X].
\]
A nonzero invariant subspace thus contains a nonzero $k_v$-line
and is stable under brackets with both root spaces. These brackets
generate $\sli(k_v)$ from any such line.

It suffices to show that the projection of $M$ to each summand
is nonzero. Indeed, the residue groups act independently. Taking
differences under one factor isolates that summand, and
irreducibility then supplies the entire summand.

If $O_v$ is unramified, lift the tuple with $u(1)$ in position $v$
and identity elsewhere to $y\in D'$. Then $y^\ell\in D'\cap N_1$
and $y_v^\ell\equiv\id+\ell E_{12}\pmod{\ell^2}$. Indeed, if
$y_v=u(1)+\ell X$, the extra term modulo $\ell^2$ is
\[
 \ell\sum_{j=0}^{\ell-1}u(j)X u(\ell-1-j).
\]
It vanishes since the sums of the zeroth, first and second powers
of $j$ vanish modulo $\ell$. The projection of $M$ at $v$ is
therefore nonzero.

Now suppose that $O_v$ is ramified and the projection is zero.
The ring $O_v/\mathfrak m_v^2$ has characteristic $\ell$ and is
isomorphic to $k_v[\epsilon]/(\epsilon^2)$. One may lift $k_v$
by the roots of $X^{|k_v|}-X$ and take the image of a uniformizer
for $\epsilon$.

Since the projection vanishes, reduction at $v$ modulo
$\mathfrak m_v^2$ factors as
\[
 D'\longrightarrow\prod_w\SL_2(k_w)
 \longrightarrow\SL_2\bigl(k_v[\epsilon]/(\epsilon^2)\bigr).
\]
For $w\ne v$ the factor $\SL_2(k_w)$ maps into the abelian kernel
$\id+\epsilon\sli(k_v)$, hence trivially by perfectness. Indeed,
\[
 \diag(2,2^{-1})\,u(t)\,\diag(2^{-1},2)\,u(t)^{-1}=u(3t).
\]
Since $3$ is a unit, all upper unipotents are commutators. Together
with their lower triangular conjugates they generate $\SL_2(k_w)$.

The remaining factor acts by a section.
By Lemma~\ref{sections}, after conjugation the image is the constant
$\SL_2(k_v)$.

Each element of $D$ normalizes the constant group. After dividing
by its constant reduction we obtain $\id+\epsilon X$, which still
normalizes the group. Reduction is injective on the constant group, so
\[
 (\id+\epsilon X)g(\id-\epsilon X)=g+\epsilon[X,g]=g
 \qquad (g\in\SL_2(k_v)).
\]
Thus $X=c\id$. The determinant of the original matrix is in
$\F_\ell^\times$ and agrees with that of its reduction. Hence
\[
 1=\det(\id+\epsilon X)=1+2\epsilon c,
\]
so $c=0$. The image of $D$ then consists of constant matrices,
contradicting the spanning hypothesis.

We have proved $M=N_1/N_2$. The commutator on
$N_1/N_2$ and $N_j/N_{j+1}$ induces the matrix bracket in
$N_{j+1}/N_{j+2}$. As each $\sli(k_v)$ is spanned by its brackets,
induction proves surjectivity on every successive quotient.
Closedness and the residual hypothesis complete the proof.
\end{proof}

\Needspace{6\baselineskip}
\subsection{Relations between two factors}

Let $B=A_i\times A_j$. When $E_i=E_j$ we distinguish the primes of
the two copies of this field by the factor on which they act.

\Needspace{5\baselineskip}
\begin{proposition}\label{detect}
If $\rho_{B,\ell}(G_K)'\ne\SL_2(R_\ell)$ for $\ell\ge7$, at least
one of the following assertions holds.
\begin{enumerate}[label=\upshape(\arabic*),leftmargin=*,widest=2]
\item For some $a\in\{i,j\}$ there is an extension $L/K$ of degree
at most $12$ with $\ell\mid i_\ell(A_a,L)$.
\item Over an extension of degree at most two the hypothesis of
Lemma~\ref{graph} holds at $\ell$ for $A_i,A_j$.
\end{enumerate}
\end{proposition}
\begin{proof}
Let $D=\rho_{B,\ell}(G_K)$ and suppose that (1) fails. Then over
every extension of degree at most $12$ the image for each of the
two individual varieties spans the entire integral matrix algebra.
In particular its projection to every residue field $k$ spans
$M_2(k)$ over $\F_\ell$.

We claim that every projective residual projection contains
$\PSL_2(k)$. Otherwise, by Dickson's classification
\cite[Theorems~2.2 and 3.5]{Giudici}, it is contained in a point
stabilizer, a dihedral group, one of $A_4,S_4,A_5$, or a conjugate
of $\PGL_2(k_0)$ for a proper subfield $k_0$.

A point stabilizer has triangular lifts. In the next cases we can
pass to a cyclic projective subgroup at cost at most $12$ in the
index. Indeed the dihedral case costs at most two and the three
exceptional groups have cyclic subgroups of indices $4,6,12$.
Intersecting with these subgroups does not increase the index.
The lifts of a cyclic projective group commute, so cannot span
$M_2(k)$.

In the subfield case restrict to the inverse image of
$\PSL_2(k_0)$ and require that the determinant be a square in
$\F_\ell^\times$. The combined index is at most four. In suitable
coordinates each lift $y$ satisfies
\[
 y=cA,\qquad A\in\SL_2(k_0),\qquad
 c^2=\det y\in(\F_\ell^\times)^2.
\]
Thus $c\in\F_\ell$, so the span lies in $M_2(k_0)$. This proves
the claim.

The projective image of $D'$ is therefore a subdirect product of
the groups $\PSL_2(k_v)$. If it is proper, two factors are identified
by an isomorphism.

To see this, consider a minimal subproduct on which
surjectivity fails. Goursat's lemma identifies the last simple
factor with a quotient of the remaining product. Only one of the
commuting factors can map nontrivially onto this nonabelian simple
group.

Equality of orders implies equality of the residue degrees.
By the description of $\Aut(\PSL_2(k))$ in \cite[\S2]{Giudici}
the isomorphism is induced by a field isomorphism followed by
conjugation. After these identifications the corresponding two
projective coordinates of $D'$ agree.

The same is true for $D$, since it normalizes $D'$ and the
centralizer of $\PSL_2(k)$ in $\PGL_2(k)$ is trivial. For the latter
assertion a lift of a centralizing element commutes with the
elementary unipotents up to scalars, and their traces force the
scalars to be one. Thus for some field isomorphism $\sigma$ and
some invertible matrix $C$ the original residual coordinates satisfy
\[
 \overline\rho_w(\gamma)=
 \eta(\gamma) C\sigma(\overline\rho_v(\gamma))C^{-1}
                   \qquad(\gamma\in G_K).
\]
The scalar $\eta$ is a character. Since $\sigma$ fixes $\F_\ell$,
taking determinants yields
\[
 \eta(\gamma)^2=
 \frac{\det\overline\rho_w(\gamma)}
      {\sigma(\det\overline\rho_v(\gamma))}=1 .
\]
Over the fixed field $L$ of $\ker\eta$, of degree at most two
over $K$, the map $z\mapsto C\sigma(z)$ intertwines the two actions.

If the two coordinates belong to the same variety, their joint
$\F_\ell$-span over $L$ lies in the proper subspace
\[
 \bigl\{(X,C\sigma(X)C^{-1}):X\in M_2(k_v)\bigr\}
      \subsetneq M_2(k_v)\times M_2(k_w).
\]
This contradicts the failure of (1). If they belong to distinct
varieties, the intertwining map proves (2).

Finally suppose the projective image of $D'$ is full.
Let $\overline{D'}$ be the reduction of $D'$ in
$F=\prod_v\SL_2(k_v)$. Then $F=\overline{D'}Z(F)$.
By perfectness,
\[
 F=F'=\bigl(\overline{D'}Z(F)\bigr)'
   =(\overline{D'})'\subseteq\overline{D'}.
\]
The spanning hypothesis at the ramified places in
Lemma~\ref{lift} follows from the failure of (1) already over $K$.
That lemma now implies $D'=\SL_2(R_\ell)$.
\end{proof}

\Needspace{8\baselineskip}
\section{Exceptional primes}\label{exceptions}

\Needspace{6\baselineskip}
\subsection{The product of the primes}

Fix a pair $i<j$. Let $J_{ij}$ consist of $2,3,5$ and the primes
$\ell\ge7$ for which the derived image of $A_i\times A_j$ is
a proper subgroup of $\SL_2(R_\ell)$.

The extensions in Proposition~\ref{detect} may vary with $\ell$.
For $t$ primes their compositum has degree at most $12^t$ over $K$.
To eliminate $t$ from the bound for the product of the primes,
we use a variant of the argument in \cite[\S2]{Lombardo}.

\Needspace{5\baselineskip}
\begin{lemma}\label{prodlemma}
Let $\{u_\ell\}$ be a family of distinct integers greater than one.
Suppose that every product of $t$ different members is at most
$XY^t$, where $X\ge1$ and $Y>1$. Then the family is finite and
\[
              \prod_\ell u_\ell\le T_0^{T_0}X^5,\qquad T_0=Y^{5/4}.
\]
\end{lemma}
\begin{proof}
Taking $t=1$ proves finiteness. By distinctness, the product of
the factors at most $T_0$ is bounded by $T_0^{T_0}$. If $k>0$
factors remain, then
\[
 Y^{5k/4}<\prod_{u_\ell>T_0}u_\ell\le XY^k.
\]
Thus $Y^k<X^4$, and the remaining product is at most $X^5$.
\end{proof}

In case (1) of Proposition~\ref{detect} the isogeny estimate
applies to the square of a single factor, and in case (2) to
$A_i\times A_j$. Both have dimension at most $2r$. Let
$\alpha=\tau_{2r}$, so that $\tau_{4r}=8\alpha$. For $x\ge1$ define
\begin{equation}\label{constants}
 \begin{aligned}
 T&=13^{5\alpha/4},&
 Z(x)&=T^T(10^4c_{2r}x)^{5\alpha},\\
 P(x)&=30 Z(x)^{5/2},&
 W(x)&=\left(2^{8r+2}(16r)^2c_{4r}\,xP(x)^{8r+1}\right)^{8\alpha}.
 \end{aligned}
\end{equation}

\Needspace{5\baselineskip}
\begin{proposition}\label{radical}
Each set $J_{ij}$ is finite and
\[
                   M_{ij}:=\prod_{\ell\in J_{ij}}\ell\le P(x).
\]
\end{proposition}
\begin{proof}
Partition the primes $\ell\ge7$ in $J_{ij}$ into three classes
according to Proposition~\ref{detect}. In case (1) distinguish
between $A_i$ and $A_j$. If several choices are possible, choose
one, together with a corresponding extension.

Let $J_0$ consist of $t$ primes in one class, and let $L$ be the
compositum of the chosen extensions. Then $[L:K]\le12^t$.

In either individual class the same $a\in\{i,j\}$ works throughout.
By Proposition~\ref{span},
\[
 \prod_{\ell\in J_0}\ell
 \ \le\ \prod_{\ell\in J_0}i_\ell(A_a,L)
 \ \le\ b(12^td,2r,2H_0).
\]
In the graph case the isomorphisms remain equivariant over $L$.
Lemma~\ref{graph} therefore yields
\[
 \left(\prod_{\ell\in J_0}\ell\right)^2
 \ \le\ \prod_{\ell\in J_0}\ell^{2f_\ell}
 \ \le\ b(12^td,2r,2H_0).
\]

To apply Lemma~\ref{prodlemma} we absorb the logarithm of the
extension degree into a geometric progression. Since
$H_0\ge\max\{1,\log d\}$, Bernoulli's inequality implies
\[
 \max\{2H_0,\log(12^td),1\}
 \le (2+3t)H_0\le 100(26/25)^tH_0 .
\]
As $12(26/25)^2<13$, the isogeny bound \eqref{b} becomes
\[
 b(12^td,2r,2H_0)
 \le (10^4c_{2r}x)^\alpha(13^\alpha)^t.
\]
Apply Lemma~\ref{prodlemma} to the primes in each of the first two
classes and to their squares in the third. The three products of
primes are at most $Z(x),Z(x),Z(x)^{1/2}$, respectively.
Including $2,3,5$ proves the assertion.
\end{proof}

\Needspace{6\baselineskip}
\subsection{The powers of the primes}

Let $B=A_i\times A_j$, $m=g_i+g_j$ and $M=M_{ij}$. Define
\[
 L_{ij}=K(B[2M],\mu_8),\qquad
 \ell^{a_{ij,\ell}}=i_\ell(B,L_{ij})\quad(\ell\in J_{ij}).
\]
For $\ell\notin J_{ij}$ let $a_{ij,\ell}=0$ by convention.
Over $L_{ij}$ the action is trivial modulo every odd prime
dividing $M$ and modulo $4$ at $2$. Adjoining $\mu_8$ ensures
that the determinant at $2$ has a square root in $1+4\Z_2$.

\Needspace{5\baselineskip}
\begin{proposition}\label{joint}
For each pair $i<j$ we have
\[
              \prod_\ell\ell^{a_{ij,\ell}}\le 2^{-8\alpha}W(x).
\]
\end{proposition}
\begin{proof}
Let $P=P(x)$. The module $B[2M]$ is free of rank two over
$\End_K(B)/2M\End_K(B)$, a ring of order $(2M)^m$. Hence
$[K(B[2M]):K]\le(2M)^{4m}$.

Since $4\mid 2M$, every element of $G_{K(B[2M])}$ acts trivially
on $B[4]$. Taking determinants on either factor shows that
$\chi_2$ is trivial modulo $4$ on this group. Thus $K(B[2M])$
already contains $\mu_4$, so $[L_{ij}:K(B[2M])]\le2$. Hence
\[
 [L_{ij}:K]\le 2(2M)^{4m}\le 2^{8r+1}P^{8r}.
\]
In particular, since $\log P\le\sqrt P$ and $H_0\ge\max\{1,\log d\}$,
\[
 \log[L_{ij}:\Q]\le H_0+(8r+1)\log 2+8r\log P
                 \le 16rH_0\sqrt P.
\]
The same bound holds for $4H_0$. Since $\tau_{4r}=8\alpha$,
Proposition~\ref{span} and \eqref{b} imply
\begin{align*}
 \prod_\ell\ell^{a_{ij,\ell}}
 &\le b([L_{ij}:\Q],4r,4H_0)\\
 &\le \left(2^{8r+1}(16r)^2c_{4r}\,xP^{8r+1}\right)^{8\alpha}
  =2^{-8\alpha}W(x). \qedhere
\end{align*}
\end{proof}

\Needspace{8\baselineskip}
\section{Congruence subgroups for a pair}\label{local}

Fix $i<j$. We need a congruence subgroup in which the two
coordinates vary independently. We therefore apply the group-theoretic
results of \cite{Single} to the joint image on $B=A_i\times A_j$,
viewed as a matrix group over
\[
 R=\End_K(B)\otimes\Z_\ell=R_{i,\ell}\times R_{j,\ell}.
\]
This ring is a product of rings of integers of finite extensions
of $\Q_\ell$. Its rank over $\Z_\ell$ is $m=g_i+g_j$.
For $R$ and its factors let
\[
 B_\ell(t;R)=\ker\bigl(\SL_2(R)\longrightarrow
           \SL_2(R/\ell^tR)\bigr)\quad(t\ge1),\qquad
 B_\ell(0;R)=\SL_2(R).
\]

At odd primes the exponent $a_{ij,\ell}$ of the additive index
suffices as a congruence level. The extra term at $2$ will be
absorbed by the factor $2^{-8\alpha}$ in Proposition~\ref{joint}.
Let
\[
 t_{ij,\ell}=t_{ji,\ell}=
 \begin{cases}
 a_{ij,\ell} & \text{if }\ell\ne2,\\
 a_{ij,2}+\lceil\log_2(3m)\rceil & \text{if }\ell=2.
 \end{cases}
\]

\Needspace{8\baselineskip}
\begin{corollary}\label{pair}
Let $\pr_{i,j}$ denote projection onto factors $i$ and $j$.
For every prime $\ell$,
\[
 \pr_{i,j}(\Gamma_\ell')\supseteq
 B_\ell(t_{ij,\ell};R_{i,\ell})\times
 B_\ell(t_{ij,\ell};R_{j,\ell}).
\]
Moreover, $\prod_\ell\ell^{t_{ij,\ell}}\le W(x)$.
\end{corollary}
\begin{proof}
By compactness, $\pr_{i,j}(\Gamma_\ell')=(\pr_{i,j}\Gamma_\ell)'$.
For $\ell\notin J_{ij}$ both sides of the asserted inclusion are
therefore $\SL_2(R)$ by the definition of $J_{ij}$.

Suppose that $\ell\in J_{ij}$. Let $D=\rho_{B,\ell}(G_{L_{ij}})$,
and let $k=1$ for odd $\ell$ and $k=2$ for $\ell=2$. By the choice
of $L_{ij}$,
\[
 D\subseteq \id+\ell^k M_2(R),\qquad
 \det D\subseteq
 \begin{cases}
 1+\ell\Z_\ell & \text{if }\ell\ne2,\\
 1+8\Z_2 & \text{if }\ell=2.
 \end{cases}
\]
Squaring maps $1+\ell^k\Z_\ell$ isomorphically onto the indicated
group of units. Taking the square root in $1+\ell^k\Z_\ell$ defines
a continuous homomorphism
\[
 \nu:D\longrightarrow B_\ell(k;R),\qquad
 y\longmapsto(\det y)^{-1/2}y .
\]
The image $S=\nu(D)$ is compact, hence closed in $B_\ell(k;R)$.
It is pro-$\ell$ since the successive congruence quotients of
$B_\ell(k;R)$ are $\ell$-groups.
Multiplication by the central units $(\det y)^{-1/2}\in\Z_\ell^\times$
preserves the span and leaves commutators unchanged. Thus
\[
 \Span_{\Z_\ell}S=\Span_{\Z_\ell}D=\BB_\ell(B,L_{ij}),
 \qquad S'=D'\subseteq\pr_{i,j}(\Gamma_\ell').
\]

For odd $\ell$ the projection $\Theta(X)=X-\tfrac12\tr(X)\id$
maps $M_2(R)$ onto $\sli(R)$ and $\BB_\ell(B,L_{ij})$ onto
$\mathcal L(S)=\Span_{\Z_\ell}\Theta(S)$. Hence
\[
 [\sli(R):\mathcal L(S)]
 \le [M_2(R):\BB_\ell(B,L_{ij})]=\ell^{a_{ij,\ell}}.
\]
Since $\BB_\ell(B,L_{ij})$ reduces to $\F_\ell\id$ modulo $\ell$,
we have $a_{ij,\ell}\ge1$. By \cite[Proposition~3.2]{Single},
\[
                   S'\supseteq B_\ell(a_{ij,\ell};R).
\]

At $2$ the projection $\Theta$ is no longer integral.
Here \cite[Proposition~4.1]{Single} uses the index of the span of
$S$ in $M_2(R)$. Since $S\subseteq B_2(2;R)$ and this index is
$2^{a_{ij,2}}$, the proposition applied with rank $m$ yields
\[
       S'\supseteq B_2\bigl(a_{ij,2}+\lceil\log_2(3m)\rceil;R\bigr).
\]
In both cases $B_\ell(t_{ij,\ell};R)$ is the product of the two
congruence subgroups in the statement.

Finally, $2^{\lceil\log_2(3m)\rceil}\le 6m\le 12r\le 2^{8\alpha}$.
Thus Proposition~\ref{joint} yields
\[
 \prod_\ell\ell^{t_{ij,\ell}}
 =2^{\lceil\log_2(3m)\rceil}\prod_\ell\ell^{a_{ij,\ell}}
 \le W(x). \qedhere
\]
\end{proof}

\Needspace{8\baselineskip}
\section{From pairs to the product}\label{combine}

\Needspace{6\baselineskip}
\subsection{Commutators}

Fix $i$. For each $j\ne i$, Corollary~\ref{pair} prescribes the
$i$-th coordinate up to a congruence condition while fixing the
$j$-th coordinate at the identity. To fix all the other coordinates
simultaneously, we follow \cite[\S3]{LombardoProducts} and take
successive commutators.

For group elements let $(s,t)=sts^{-1}t^{-1}$. For subgroups
the same notation denotes the closed subgroup generated by these
commutators. As in \S\ref{lifting}, let $u(z)=\id+zE_{12}$ and
$v(z)=\id+zE_{21}$.

\Needspace{5\baselineskip}
\begin{lemma}\label{commute}
Let $R$ be a finite product of rings of integers of finite
extensions of $\Q_\ell$, and abbreviate $B_\ell(a;R)$ to $B(a)$.
For $a,b\ge1$, with $a,b\ge2$ if $\ell=2$, one has
\[
 (B(a),B(b))\supseteq B(a+b+v_\ell(2)).
\]
For $\ell\ge7$ the inclusion holds also if one or both of $a,b$
are zero.
\end{lemma}
\begin{proof}
Suppose first that $a,b>0$. For $j\ge a+b+v_\ell(2)$ the
commutator subgroup contains $u(\ell^jz)$ for all $z\in R$.
Indeed the commutator of $\diag(1+\ell^a,(1+\ell^a)^{-1})$
with $u(\ell^by)$ is
\[
                 u\big(((1+\ell^a)^2-1)\ell^b y\big),
\]
and the coefficient of $y$ has valuation $a+b+v_\ell(2)$.
Here $a\ge2$ at $2$ is essential. The subgroup is normal in
$\SL_2(R)$, so it also contains the lower root group at level $j$.
Conjugating $u(\ell^j z)$ by $v(1)$ supplies the diagonal direction
in $B(j)/B(j+1)$, since
\[
 v(1)E_{12}v(1)^{-1}=E_{12}-E_{21}-(E_{11}-E_{22}).
\]
Thus all the successive quotients at and beyond the stated level
are filled, which suffices by closedness.

For $\ell\ge7$ and $a=0<b$ use $\diag(2,2^{-1})$ in place of the
first diagonal matrix. The coefficient $4-1$ is a unit. If $a=b=0$
this same calculation supplies both elementary groups with all
parameters. They generate $\SL_2(R)$ by row reduction over each
local factor.
\end{proof}

To isolate the $i$-th coordinate we use $n-1$ pairs and take
$n-2$ commutators. Each commutator costs one additional level at
$2$. Let $G_\ell=\prod_i\SL_2(R_{i,\ell})$ and define
\[
             s_{i,\ell}=\sum_{j\ne i}t_{ij,\ell}
                             +(n-2)v_\ell(2).
\]
In particular $s_{i,\ell}=0$ for all $i$ outside the finite set
$J=\bigcup_{i<j}J_{ij}$.

\Needspace{5\baselineskip}
\begin{proposition}\label{all}
For every rational prime $\ell$,
\begin{equation}\label{contain}
               \Gamma_\ell'\supseteq
      \prod_{i=1}^n B_\ell(s_{i,\ell};R_{i,\ell}).
\end{equation}
\end{proposition}
\begin{proof}
Fix $i$, let $N_j$ be kernel of the $j$-th projection
of $\Gamma_\ell'$ for $j\ne i$. Corollary~\ref{pair} implies
\[
             \pr_i N_j\supseteq B_\ell(t_{ij,\ell};R_{i,\ell}).
\]
Order the other indices as $j_1,\ldots,j_{n-1}$ and let
\[
 C_1=N_{j_1},\qquad C_{h+1}=(C_h,N_{j_{h+1}})
                  \quad(1\le h<n-1).
\]
By normality $C_h\subseteq\bigcap_{k=1}^h N_{j_k}$. The levels
$t_{ij,\ell}$ are positive at $3$ and $5$ and at least two at $2$.
Thus Lemma~\ref{commute} applies at each step, and induction yields
\[
 \pr_i C_h\supseteq
 B_\ell\left(\sum_{k=1}^h t_{i j_k,\ell}+(h-1)v_\ell(2)
               \,;\, R_{i,\ell}\right).
\]
For $h=n-1$ the level is $s_{i,\ell}$ and every other coordinate
is trivial. The subgroups supported on the individual coordinates
commute, proving \eqref{contain}.
\end{proof}

\Needspace{6\baselineskip}
\subsection{Independence outside the exceptional set}

We adapt the argument of \cite[\S5]{Single} to the product.
Let $G=\prod_\ell G_\ell$ and let $U$ be the image of
$\Gal(\overline K/K^\cyc)$. Since the common determinant is
cyclotomic, $U=\Gamma\cap G$. For every $\ell$ we have
$\pr_\ell U\supseteq\Gamma_\ell'$. In particular, \eqref{contain}
implies $\pr_p U=G_p$ for $p\notin J$.

\Needspace{5\baselineskip}
\begin{lemma}\label{separate}
Let $J$ be a finite set containing $2,3,5$ and let $U$ be any
closed subgroup of $G$ such that $\pr_p U=G_p$ for $p\notin J$.
Then
\[
                   U=\pr_J U\times\prod_{p\notin J}G_p.
\]
\end{lemma}
\begin{proof}
Each $G_p$ with $p\notin J$ is perfect by Lemma~\ref{commute}.
Reduction to the residue fields has pro-$p$ kernel, so the only
nontrivial finite simple quotients of $G_p$ are $\PSL_2(\F_{p^f})$
for the residue degrees $f$ at $p$.

For a prime $q\in J$ the possible nonabelian simple composition
factors of finite quotients of closed subgroups of $G_q$ are
$A_5$ and groups $\PSL_2(\F_{q^a})$ with $q^a\ge4$. Indeed the
kernel of reduction and the residual centers contribute only
cyclic factors. For a subgroup of a single residual projective
factor, the assertion follows by induction on the residue degree
from Dickson's list \cite[Theorems~2.1 and~2.2]{Giudici}.

A subfield group of type $\PGL_2$ has a subgroup of type $\PSL_2$
of index at most two. The groups over $\F_2$ and $\F_3$ are
solvable. Successive projections and kernels prove the assertion
for a product and hence for $\pr_J U$.

For $x=p^f$ with $p\ge7$, the order $x(x^2-1)/2$ exceeds $60$
and determines $x$ among odd prime powers. A coincidence in
characteristic two would require
\[
 \frac{x(x^2-1)}{2}=y(y^2-1),\qquad y=2^a\ge4.
\]
Then $x>y$. Since $x$ is an odd prime power dividing
$(y-1)(y+1)$, we have $x\mid y+1$, hence $x=y+1$.
Cancelling $y(y+1)$ leaves $y+2=2(y-1)$, so $y=4$ and $x=5$,
a contradiction.

Consequently no two of the factors $\pr_J U$ and $G_p$ for
$p\notin J$ have a common nontrivial finite simple quotient.
The product criterion of Serre \cite[\S7.1, Lemme~2]{Indep}
proves the lemma.
\end{proof}

\Needspace{6\baselineskip}
\subsection{The index at the remaining primes}

For $\ell\in J$ the projections may have common finite quotients.
Their open pro-$\ell$ subgroups suffice to bound the index.

\Needspace{5\baselineskip}
\begin{lemma}\label{direct}
For a finite set of primes $J$, let $V$ be a closed subgroup of
$\prod_{\ell\in J}G_\ell$. Suppose that $\pr_\ell V$ contains an
open normal pro-$\ell$ subgroup $P_\ell$ of $G_\ell$ for each
$\ell\in J$. Then
\[
          \left[\prod_{\ell\in J}G_\ell:V\right]
                  \le\prod_{\ell\in J}[G_\ell:P_\ell].
\]
\end{lemma}
\begin{proof}
Let $P=\prod_{\ell\in J}P_\ell$, $N=V\cap P$ and
$N_\ell=\pr_\ell N$. Since the $N_\ell$ are pro-$\ell$ groups for
distinct primes, $N=\prod_{\ell\in J}N_\ell$ by the same product
criterion.

For each $\ell$ we have a surjection and an inclusion
\[
 V/N\twoheadrightarrow(\pr_\ell V)/N_\ell
          \supseteq P_\ell/N_\ell .
\]
Thus $[P_\ell:N_\ell]$ divides $[V:N]$. These indices are powers
of distinct primes, so their product $[P:N]$ also divides $[V:N]$.
Consequently
\[
 \left[\prod_{\ell\in J}G_\ell:V\right]
 =\left(\prod_{\ell\in J}[G_\ell:P_\ell]\right)
      \frac{[P:N]}{[V:N]}
 \le\prod_{\ell\in J}[G_\ell:P_\ell]. \qedhere
\]
\end{proof}

At a prime $\ell\in J$ some of the levels $s_{i,\ell}$ may be
zero. The corresponding factors are full special linear groups,
so they must be separated before we apply Lemma~\ref{direct}.

\Needspace{5\baselineskip}
\begin{proposition}\label{global}
For the cyclotomic image $U$ one has
\[
 [G:U]\le
 2^{3g(n-2)}
 \prod_{i<j}\left(\prod_\ell\ell^{t_{ij,\ell}}\right)^{3(g_i+g_j)}.
\]
\end{proposition}
\begin{proof}
At each prime separate the coordinates with $s_{i,\ell}=0$ from
those of positive level. Let $G^0$ be the product of all the former
and $G^+$ the product of the latter. All the factors of $G^0$ have
residue characteristic at least seven. We claim that
\[
                     U=G^0\times\pr_{G^+}U.
\]
By Lemma~\ref{separate} it suffices to work over the finite set
$J$. Fix $\ell\in J$ with a level-zero coordinate and denote the
product of all its level-zero coordinates by $D_\ell$.
By \eqref{contain}, $\pr_\ell U$ contains $D_\ell$ supported in
these coordinates.

Consider the inverse image of $D_\ell$ in $\pr_J U$,
\[
 V_\ell=\pr_J U\cap
 \left(D_\ell\times\prod_{q\in J\setminus\{\ell\}}G_q\right).
\]
Its projection at $\ell$ is $D_\ell$. By the composition factor
argument of Lemma~\ref{separate}, $D_\ell$ and the projection at
the remaining primes have no common nontrivial finite simple quotient.
Hence
\[
 V_\ell=D_\ell\times\pr_{J\setminus\{\ell\}}V_\ell .
\]
In particular $\pr_J U$ contains $D_\ell$ supported at $\ell$
alone. Repeating the argument for each $\ell$ proves the decomposition.

Apply Lemma~\ref{direct} to the projection onto $G^+$, grouping
its coordinates by rational prime and taking the product of the
positive-level subgroups in \eqref{contain} at each prime.
For $s\ge1$ the order of the congruence quotient is
\[
 [\SL_2(R_{i,\ell}):B_\ell(s;R_{i,\ell})]
   =\ell^{3g_i s}\prod_{\lambda\mid\ell}
       (1-|k_\lambda|^{-2})\le\ell^{3g_i s}.
\]
Indeed, reduction is surjective by elementary matrices. Over each
local quotient the fraction of unimodular first columns is
$1-|k_\lambda|^{-2}$, and for each such column the number of possible
second columns equals the order of the local quotient.

Thus $[G:U]\le\prod_{\ell,i}\ell^{3g_i s_{i,\ell}}$. For each
$\ell$ the contributions of the two members of a pair combine as
\[
 \sum_i 3g_i s_{i,\ell}
 =3\sum_{i<j}(g_i+g_j)t_{ij,\ell}+3g(n-2)v_\ell(2).
\]
Taking the product over $\ell$ proves the proposition.
\end{proof}

\Needspace{8\baselineskip}
\section{The adelic index}\label{end}

\Needspace{6\baselineskip}
\begin{proof}[Proof of Theorem~\ref{refined}]
The common determinant fits into the exact sequence
\[
 1\longrightarrow G\longrightarrow\Delta
 \xrightarrow{\ \det\ }\ZZ^\times\longrightarrow1.
\]
A section sends $u$ to the tuple with entry $\diag(u,1)$ on
each factor. Restriction to $\Gamma$ has kernel $U$ and image
the cyclotomic image of $G_K$. Consequently
\[
 [\Delta:\Gamma]=[K\cap\Q(\mu_\infty):\Q]\,[G:U].
\]
By Proposition~\ref{global} and Corollary~\ref{pair},
\[
 [G:U]\le 2^{3g(n-2)}W(x)^{3\sum_{i<j}(g_i+g_j)}
        =2^{3g(n-2)}W(x)^{3g(n-1)}.
\]
The last equality counts each $g_i$ once for each of the other
$n-1$ factors. This proves the index bound.

By Proposition~\ref{radical}, no prime in $S$ belongs to any
$J_{ij}$. Thus Proposition~\ref{all} and Lemma~\ref{separate}
supply the full determinant kernel on $S$.

To recover the determinant on $S$, let $\Q(\mu_S)$ be the field
generated by the roots of unity whose orders have all their prime
divisors in $S$. The field $K\cap\Q(\mu_S)$ is unramified at
every finite prime, since $K$ is unramified at the primes in $S$
and $\Q(\mu_S)$ is unramified elsewhere. By Minkowski's theorem
it is $\Q$. We obtain
\[
 \det(\pr_S\Gamma)=\prod_{\ell\in S}\Z_\ell^\times,
 \qquad \pr_S U=\prod_{\ell\in S}G_\ell .
\]
It follows that $\pr_S\Gamma=\prod_{\ell\in S}\Delta_\ell$.

Finally, let $\pi_I$ denote projection onto the factors indexed
by $I$ at all primes. Then $\pi_I U=\Gal(F_I/K^\cyc)$ under the
natural identification. For disjoint $I,J$ the two extensions are
Galois, and restriction identifies the image on their compositum
with the fibre product
\[
 \pi_{I\cup J} U=
 \bigl\{(\sigma,\tau)\in\pi_I U\times\pi_J U:
    \sigma|_{F_I\cap F_J}=\tau|_{F_I\cap F_J}\bigr\}.
\]
Both restriction maps onto $\Gal(F_I\cap F_J/K^\cyc)$ are
surjective. Hence
\[
 [F_I\cap F_J:K^\cyc]
 =[\pi_I U\times\pi_J U:\pi_{I\cup J}U]\le [G:U].
\]
Applying the same argument to the subfamily indexed by $I\cup J$
proves the last assertion.
\end{proof}

\Needspace{6\baselineskip}
\begin{proof}[Proof of Theorem~\ref{main}]
Let $u=dH^2$. By \eqref{constants}, $P(x)$ is a monomial of degree
$25\alpha/2$ in $x$. Thus
\[
 W(\kappa_r^2 u)=W(\kappa_r^2)u^{\omega_r},\qquad
 \omega_r=8\alpha\left(1+(8r+1)\frac{25\alpha}{2}\right).
\]
Since $[K\cap\Q(\mu_\infty):\Q]\le d\le u$ and $g\le rn$,
Theorem~\ref{refined} implies
\[
 [\Delta:\Gamma]\le
 \left(2^{3r}W(\kappa_r^2)^{3r}u^{1+3r\omega_r}\right)^{n(n-1)}.
\]
The theorem follows with
\[
 C_r=2^{3r}W(\kappa_r^2)^{3r},\qquad
 \gamma_r=1+3r\omega_r. \qedhere
\]
\end{proof}

\section*{Acknowledgements}
The author is grateful to Dr. Yannan Wang for helpful discussions and for assistance in verifying some of the explicit numerical constants in the height and exceptional-prime estimates.

\end{document}